\documentclass[a4paper,14pt]{article}

\usepackage{mathtools, nicematrix}
\usepackage[left=20mm, top=20mm, right=20mm, bottom=20mm, nohead]{geometry}
\usepackage[T1,T2A]{fontenc}
\usepackage[utf8]{inputenc}
\usepackage[english]{babel}
\usepackage{amsmath}
\usepackage{amsfonts,amssymb}
\usepackage{amsthm}
\usepackage[electronic]{ifsym}
\usepackage{authblk}
\usepackage{hyperref}
\usepackage[nameinlink, capitalize]{cleveref}
\usepackage[shortlabels]{enumitem}

\theoremstyle{theorem}
\newtheorem{theorem}{Theorem}[section]

\theoremstyle{definition}
\newtheorem{definition}[theorem]{Definition}
  
\theoremstyle{lemma}
\newtheorem{lemma}[theorem]{Lemma}

\theoremstyle{proposition}
\newtheorem{proposition}[theorem]{Proposition}

\theoremstyle{remark}
\newtheorem*{remark}{Remark}

\theoremstyle{corollary}
\newtheorem{corollary}[theorem]{Corollary}

\theoremstyle{conjecture}

\theoremstyle{definition}

\theoremstyle{question}
\newtheorem{question}[theorem]{Question}

\newcommand{\R}{\mathbb{R}}
\newcommand{\N}{\mathbb{N}}
\newcommand{\Q}{\mathbb{Q}}

\newcommand{\Z}{\mathbb{Z}}

\newcommand{\supp}{\mathrm{supp}}
\newcommand{\OR}{\mathrm{OR}}
\newcommand{\OSR}{\mathrm{OSR}}
\newcommand{\Th}{\mathrm{Th}}

\newcommand{\IP}{\mathrm{IP}}

\newcommand{\IOpen}{\mathsf{IOpen}}
\newcommand{\Txy}{\mathsf{T_{x^y}}}
\newcommand{\Exp}{\mathrm{Exp}}
\newcommand{\Log}{\mathrm{Log}}
\newcommand{\Ttwo}{\mathsf{T_2}}
\newcommand{\RCF}{\mathsf{RCF}}
\newcommand{\OF}{\mathsf{OF}}
\newcommand{\EF}{\mathsf{EF}}
\newcommand{\DOR}{\mathsf{DOR}}
\newcommand{\DOSR}{\mathsf{DOSR}}
\newcommand{\ZDOSR}{\mathbb{Z}\text{-}\mathsf{DOSR}}
\newcommand{\Txygen}{\mathsf{T_{x^y}^{gen}}}
\newcommand{\ZDOR}{\mathbb{Z}\text{-}\mathsf{DOR}}

\newcommand{\teip}{\mathsf{TEIP}}

\begin{document}
\title{On a fragment of the universal theory of the real exponential field and $x^y$-integer parts of its models}
\author{Konstantin Kovalyov}
\affil{
Steklov Mathematical Institute of Russian Academy of Sciences, Moscow, Russia

\href{mailto:kovalyov.ka@mi-ras.ru}{kovalyov.ka@mi-ras.ru}
}

\maketitle

\begin{abstract}
In this paper, we study the theory of exponential fields augmented by the axioms
\[
\exp(x) \geq 1 + x + \dots + \frac{x^n}{n!}
\]
for each odd $n \in \N$, studied in \cite{Dahn1983}, where it is denoted by $\Ttwo$. We prove that $\Ttwo$ axiomatizes a substantial fragment of the universal theory of the real exponential field $(\R, e^x)$. Namely, every true purely universal sentence in which exponentiation occurs only in subterms of the form $\exp(x)$ for a fixed variable $x$ is provable in $\Ttwo$. It remains unknown whether the universal theory of $(\R, e^x)$ is provable in $\Ttwo$.

Based on this result, we establish an analogue of Shepherdson's Theorem for real closed exponential fields satisfying $\Ttwo$. Namely, the $x^y$-integer parts (that is, integer parts whose positive parts are closed under $x^y=\exp(y\log x)$) of models $\RCF + \Ttwo$ are exactly the models of the theory of quantifier-free induction $\IOpen$ together with a finite set of natural axioms for $x^y$ and a scheme of generalized Bernoulli inequalities. 
\end{abstract}

\section{Introduction}\label{section_introduction}

Recall that $\IOpen$ denotes the theory of discretely ordered semirings with quantifier-free induction in the pure arithmetic language.
The theory $\IOpen$ is well known and has been extensively studied; see, for instance, \cite{shepherdson:1964,wilkie1978, van_den_dries1980,van_den_dries1980_weak_arithm,MACINTYRE1989, mourgues:1993, glivicka2017shepherdsons, kovalyov2024} and the references therein. In particular, $\IOpen$ is known for Shepherdson's Theorem \cite{shepherdson:1964}, which states that the models of $\IOpen$ are precisely the nonnegative integer parts of real closed fields (a discretely ordered subring $\mathcal M$ of an ordered ring $\mathcal R$ is called an \emph{integer part} if every element of $\mathcal R$ admits an integer part in $\mathcal M$). Moreover, M. H. Mourgues and J.-P. Ressayre \cite{mourgues:1993} proved that every real closed field admits an integer part. This yields an algebraic method for constructing models of $\IOpen$.

Several extensions of Shepherdson's Theorem have been studied; see, for instance, \cite{ITA_2008__42_1_105_0, jerabek2022, jerabek2024, kovalyov2026}. These papers employ the notions of \emph{exponential integer parts} and \emph{$x^y$-integer parts} of \emph{exponential fields}. Recall that if $\mathcal M$ is an integer part of an exponential field $(\mathcal R, \exp)$, then $\mathcal M$ is called an exponential integer part of $(\mathcal R, \exp)$ if its positive part is closed under $\exp$, and $\mathcal M$ is called an $x^y$-integer part of $(\mathcal R, \exp)$ if its positive part is closed under $x^y = \exp(y \log x)$. Note that every base-$2$ real closed exponential field (RCEF for short) satisfying the growth axiom admits an exponential integer part (see \cite{ressayre:1993}).
In \cite{jerabek2024}, E. Jeřábek showed that the theory of the class of exponential integer parts of RCEFs satisfying the growth axiom is axiomatized by the theory $\IOpen$ together with the axioms
\begin{align*}
    &\exp(1) = 2,  \quad \exp(x + y) = \exp(x) \exp(y), \quad \exp(x) > x, 
    \\
    &(x > 0) \to \exists y \ \big(\exp(y) \leq x < \exp(y + 1) \big), 
\end{align*}
which is denoted in \cite{jerabek2024} by $\teip_{2^x}^+$.
In \cite[Theorem 4.26]{kovalyov2026}, the author showed that the models of the theory $\IOpen + \Txy$ are precisely the $x^y$-integer parts of RCEFs satisfying the well-known inequality (see, for instance, \cite{Dahn1983, vandendries:1984})
\[
\forall x \ \big(\exp(x) \geq 1 + x\big),
\]
where $\Txy$ is a certain finite set of natural axioms for $x^y$, including the  Bernoulli inequality (see \cref{section_preliminaries} for the precise definitions). Moreover, several weaker forms of Shepherdson's Theorem were obtained for the theories $\IOpen(exp)$ and $\IOpen(x^y)$ of quantifier-free induction in the corresponding languages.

It worth noting that E. Jeřábek proved that the theory $\teip_{2^x}^+$ is not $\Pi_1$-conservative over $\IOpen$ (see \cite[Example 4.9]{jerabek2024}). Since the theory $\IOpen + \Txy$ implies $\teip_{2^x}^+$, this result applies to the theories considered in this paper as well.

Such correspondences between fields and models of weak arithmetical theories yield provability results for these theories. Originally, J. Shepherdson \cite{shepherdson:1964} proved that, for instance, irrationality of $\sqrt{2}$ is not provable in $\IOpen$ (see also \cite{MACINTYRE1989} for further results). This result was strengthened in \cite{kovalyov2026}, where a similar technique was used to show that irrationality of $\sqrt{2}$ is not provable in the even stronger theory $\IOpen(x^y)$ of quantifier-free induction in the arithmetical language expanded by $x^y$ (see \cite[Corollary 5.16]{kovalyov2026}). On the other hand, one can obtain positive provability results in weak arithmetical theories. For example, in \cite{wilkie1978}, A. Wilkie showed via Shepherdson's Theorem that $\IOpen$ is $\forall$-conservative over the theory of discretely ordered $\Z$-semirings. Another positive result was obtained in \cite{kovalyov2026}, where it was shown that a certain form of Bernoulli inequality for rational parameters is provable in $\IOpen + \Txy$. 

Such results motivate the study of extensions of Shepherdson's Theorem. A full analogue of Shepherdson's Theorem for $\IOpen(x^y)$ is still unknown, although there is a partial result in \cite{kovalyov2026}. In this paper, we establish an analogue of Shepherdson's Theorem for the fragment $\IOpen + \Txygen$ of $\IOpen(x^y)$, where $\Txygen$ is obtained from $\Txy$ by adding the scheme
\[
\forall x\ \forall y > 0\ \forall z > 0 \ \Bigg(\Big(\frac{y}{z}\Big)^x
\geq
\sum_{k = 0}^n {x \choose k}\Big(\frac{y}{z}-1\Big)^k\Bigg),
\quad \text{for all odd } n \in \N
\]
which we call the \emph{generalized Bernoulli inequalities}. To state our result more precisely, let $\Ttwo$ denote the theory of exponential fields together with the scheme of inequalities
\[
\forall x \ \Big(\exp(x) \geq \sum_{k = 0}^n \frac{x^k}{k!}\Big)
\quad \text{for all odd } n \in \N.
\]
This theory was introduced and studied in \cite{Dahn1983}. We prove that models of $\IOpen + \Txygen$ are precisely $x^y$-integer parts of real closed exponential fields satisfying $\Ttwo$ (see \cref{theorem_x^y_integer_parts_of_RCF+T2}). This result naturally extends our previous result for $\IOpen + \Txy$ from \cite{kovalyov2026} and can be viewed as a classification of $x^y$-integer parts of models of a quite natural theory $\RCF + \Ttwo$, where $\RCF$ denotes the theory of real closed fields.  Note that all the above inequalities hold in the corresponding standard models (namely, $\N$ equipped with the usual binary power function and $\R$ with $\exp(x)=e^x$).

To prove \cref{theorem_x^y_integer_parts_of_RCF+T2}, we show that $\Ttwo$ proves a substantial fragment of the universal theory of $\R_{\exp} := (\R, e^x)$, see \cref{theorem_on_universal_fragment} for a precise statement. Namely, we show that if $\varphi$ is a universal $\mathcal L_{\OR}(\exp)$-sentence that is true in $\R_{\exp}$ and every occurrence of $\exp$ in $\varphi$ is of the form $\exp(x)$ for a fixed variable $x$, then $\varphi$ is provable in $\Ttwo$ (see \cref{theorem_on_universal_fragment}(i)). The basic idea of the proof is to approximate certain exponential polynomials by ordinary polynomials. However, the proof itself is rather technical.

It is worth mentioning other works in which the universal theory of $\R_{\exp}$ has been studied. In \cite{Dahn1983}, the authors showed that the theory of exponential fields satisfying the inequality
\[
\forall x \ \big(\exp(x) \geq 1 + x\big)
\]
does not imply the inequality
\[
\forall x > 0 \ \Big(\exp(x) \geq 1 + x + \frac{x^2}{2}\Big).
\]
In \cite{servi_thesis}, T. Servi proved that the set of true universal sentences of the form
\[
\forall \vec x \ \big(t(\vec x) = 0\big),
\]
where $t(\vec x)$ is an $\mathcal L_{\OR}(\exp)$-term whose only occurrences of $\exp$ are of the form
\[
\exp(\exp(\dots \exp(x_i)\dots)),
\]
is algorithmically decidable.

Stronger decidability results are known under the assumption of the real version of Schanuel's Conjecture. In \cite{Macintyre1996OnTD}, A. Macintyre and A. Wilkie showed that, assuming the real version of Schanuel's Conjecture, the complete theory $\Th(\R_{\exp})$ is decidable; see also \cite{servi_thesis}. Recall that Schanuel's Conjecture states that if $a_1,\dots,a_n \in \mathbb C$ are linearly independent over $\Q$, then the transcendence degree of
\[
\Q(a_1,\dots,a_n,e^{a_1},\dots,e^{a_n})
\]
over $\Q$ is at least $n$. The real version of Schanuel's Conjecture is the corresponding statement restricted to $a_1,\dots,a_n \in \mathbb R$.

The paper is organized as follows. In \cref{section_preliminaries}, we introduce the necessary notation, definitions, and known results. \Cref{section_universal_fragment} contains the proof of \cref{theorem_on_universal_fragment} together with a series of technical lemmas. \Cref{section_integer_parts_of_RCF_T2} presents a classification of the $x^y$-integer parts of models of $\RCF + \Ttwo$ as models of a certain extension of $\IOpen$. Finally, \cref{section_questions} contains a brief discussion of open questions.

\section{Preliminaries}\label{section_preliminaries}

\subsection{Conventions and notation}

By a ring, we mean an associative commutative ring with unity. Structures will usually be denoted by calligraphic letters (such as $\mathcal{M}, \mathcal{F}, \mathcal{R}, \dots$), and their domains by the corresponding letters $M, F, R, \dots$. Given a language $\mathcal L$, an $\mathcal L$-structure $\mathcal M$, and a function symbol $f \notin \mathcal L$, we denote by $\mathcal L(f)$ the expansion of $\mathcal L$ by $f$, and by $(\mathcal M, f_{\mathcal M})$ the expansion of $\mathcal M$ by the function $f_{\mathcal M}$. When no confusion can arise, we omit the subscript $\mathcal M$ from interpretations of symbols of $\mathcal L$ in the structure $\mathcal M$. For example, if
\[
\mathcal M = (M, +_\mathcal M, -_\mathcal M, \cdot_\mathcal M, 0_\mathcal M, 1_\mathcal M)
\]
is a ring, we may denote it by $(M, +, -, \cdot, 0, 1)$. 

We write $\mathcal M \subseteq \mathcal N$ to indicate that $\mathcal M$ is a substructure of $\mathcal N$, and $\mathcal M \preceq \mathcal N$ to indicate that $\mathcal M$ is an elementary substructure of $\mathcal N$. Given a structure $\mathcal M$ in a language $\mathcal L$, we denote by $\Th(\mathcal M)$ the elementary theory of $\mathcal M$, that is, the set of all $\mathcal L$-sentences that hold in $\mathcal M$. For a formula $\varphi$ and a tuple of variables $\vec x = (x_1, \dots, x_n)$, we write $\varphi(\vec x)$ to indicate that all free variables of $\varphi$ are among the variables in $\vec x$. An analogous convention applies to terms. In order to simplify notation, we will sometimes omit $\forall$-quantifiers at the beginning of formulas when writing axioms of a theory. For instance, we will write 
$x + y = y + x$ instead of $\forall x \ \forall y \ (x + y = y + x)$. We will write $T_1 + T_2$ for deductive closure of the union of theories $T_1$ and $T_2$. 

We will consider ordered semirings and ordered rings (the precise definitions will be given later in this section) in the languages
$$\mathcal L_{\OSR} := (+^{(2)}, \cdot^{(2)}, 0, 1, \leq^{(2)})$$
of ordered semirings and
$$\mathcal{L}_{\OR} := (+^{(2)}, -^{(1)}, \cdot^{(2)}, 0, 1, \leq^{(2)})$$
of ordered rings, respectively. We will denote the term
$$\underbrace{1 + (1 + (1 + \dots))}_{n \text{ times}}$$
simply by $n$.

If $\mathcal M = (M, \leq, \dots)$ is an ordered structure and $a \in M$, then we set
$$M^{>a} := \{m \in M \mid m > a\}.$$
For a subset $A \subseteq M$ and an element $a_0 \in M$, we write $A > a_0$ (respectively, $A \geq a_0$) if $a > a_0$ (respectively, $a \geq a_0$) for all $a \in A$. We write $A < B$ if $a < b$ for all $a \in A$ and $b \in B$.

If $\mathcal M = (M, +, -, \cdot, 0, 1, \leq)$ is an ordered ring, then we denote by $\mathcal M^+$ the semiring of nonnegative elements
$$(M^+, +, \cdot, 0, 1, \leq),$$
where
$$M^+ := \{a \in M \mid a \geq 0\}.$$
We also denote the ordered field of real numbers by $\R$.

In any ordered ring, every $\mathcal L_\OR$-term $t(\vec x)$ is equivalent to a polynomial $p(\vec x) \in \Z[\vec x]$, and every polynomial $p(\vec x) \in \Z[\vec x]$ can be represented by an $\mathcal L_\OR$-term $t(\vec x)$. Hence, we may identify $\mathcal L_{\OR}$-terms with polynomials over $\Z$. We will also freely use polynomials from $\Q[\vec x]$ in place of $\mathcal L_\OR$-terms, since equations and inequalities involving them can be translated into equivalent $\mathcal L_\OR$-formulas by clearing denominators.

When we write $e^x$ or $\ln x$, we mean the standard base-$e$ exponential function and the natural logarithm on $\R$.

\subsection{Ordered rings and fields}

\begin{definition}
    $\mathsf{OR}$ is a theory in the language $\mathcal{L}_{\OR}$, consisting of the following axioms:
    \begin{enumerate}[start=0,label={(OR\arabic*)}]
        \item $x + (y + z) = (x + y) + z$;
        \item $x + y = y + x$;
        \item $x + 0 = x$;
        \item $x \cdot (y \cdot z) = (x \cdot y) \cdot z$;
        \item $x \cdot y = y \cdot x$;
        \item $x \cdot 1 = x$;
        \item $x \cdot (y + z) = x \cdot y + x \cdot z$;
        \item $x \leq x$;
        \item $(x \leq y \wedge y \leq x) \to x = y$;
        \item $(x \leq y \wedge y \leq z) \to x \leq z$;
        \item $x \leq y \vee y \leq x$;
        \item $x < y \to x + z < y + z$;
        \item $(x < y \wedge 0 < z) \to x \cdot z < y \cdot z$;
        \item $0 < 1$;
        \item $x + (-x) = 0$.
    \end{enumerate}
    Models of $\mathsf{OR}$ will be called \emph{ordered rings} (OR for short). 
\end{definition}

\begin{definition}
    $\mathsf{OF}$ is a theory in the language $\mathcal{L}_{\OR}$, consisting of the theory $\mathsf{OR}$ and the axiom
    $$(x \ne 0) \to \exists y \ (x \cdot y = 1).$$
    Models of $\mathsf{OF}$ will be called \emph{ordered fields} (OF for short). 
\end{definition}

\begin{remark}
    As usual, we will omit the symbol of multiplication $\cdot$ in the rest of the paper.
\end{remark}

\subsection{Discretely ordered rings and semirings}

\begin{definition}
    $\mathsf{DOR}$ is a theory in the language $\mathcal{L}_{\OR}$, consisting of the theory $\mathsf{OR}$ and the axiom
        $$x \leq 0 \vee 1 \leq x,$$
    which says that the order is discrete. Models of $\mathsf{DOR}$ will be called \emph{discretely ordered rings} (DOR for short). 
\end{definition}

\begin{definition}
    $\mathsf{DOSR}$ is a theory in the language $\mathcal{L}_{\OSR}$, consisting of the axioms (OR0)--(OR13) and the following axioms:
    $$x = 0 \vee 1 \leq x;$$
    $$x \leq y \leftrightarrow \exists z (x + z = y).$$
    Models of $\mathsf{DOSR}$ will be called \emph{discretely ordered semirings} (DOSR for short). 
\end{definition}

The theory $\mathsf{DOSR}$ will serve us as the basic arithmetic theory.

\begin{remark}
    One can freely move from models of $\mathsf{DOR}$ to $\mathsf{DOSR}$ and back. More precisely, for every DOR its nonnegative part is a DOSR and every DOSR is isomorphic to a nonnegative part of some DOR (just consider the ring of pairs $(m, n)$ modulo an equivalence relation $(m, n) \sim (m', n') :\iff m + n' = m' + n$). In the rest of the paper we are mostly dealing with DORs and their nonnegative parts without any mentioning of this equivalence.  For more details see, for instance, \cite{kaye}.
\end{remark} 

\begin{definition}
    $\mathsf{IOpen}$ is a theory in the language $\mathcal{L}_{\OSR}$, consisting of the theory $\mathsf{DOSR}$ and the open induction schema
    \begin{align*}
        \Big(\varphi(0, \overline{y}) \wedge \forall x \big(\varphi(x, \overline{y}) \rightarrow \varphi(x + 1, \overline{y})\big)\Big) \rightarrow \forall x \ \varphi(x, \overline{y}),
    \end{align*}
    where $\varphi(x, \overline{y})$ is a quantifier-free formula in the language $\mathcal{L}_{\OSR}$.
\end{definition}

\subsection{Real closed fields}

\begin{definition}
    $\mathsf{RCF}$ is a theory in the language $\mathcal{L}_{\OR}$, consisting of the theory $\mathsf{OF}$ and the scheme 
    $$(x < y \wedge t(x, \overline{w}) \leq 0 \wedge t(y, \overline{w}) \geq 0) \rightarrow \exists z ( (x \leq z \leq y) \wedge t(z, \overline{w}) = 0)$$
    for every $\mathcal L_{\OR}$-term $t(x, \overline{w})$. Models of $\mathsf{RCF}$ will be called \emph{real closed fields} (RCF for short).  
\end{definition}

For a detailed exposition of real closed fields, see, for instance, \cite{lang} and \cite{marker}. Here we state only the results that we will need.

\begin{definition}
    If $\mathcal F \subseteq \mathcal R$ are ordered fields, then $\mathcal R$ is called a \emph{real closure} of $\mathcal F$ if $\mathcal R$ is real closed and the extension $\mathcal F \subseteq \mathcal R$ is algebraic.
\end{definition}

\begin{theorem}[{\cite[Chapter XI, Theorem 2.9]{lang}}]\label{theorem_real_closure_exists_and_unique}
    For every ordered field $\mathcal F$ there exists its real closure $\mathcal R$. Moreover, this $\mathcal R$ is unique up to an isomorphism fixing $F$.
\end{theorem}

\begin{remark}
    Due to the theorem above one can speak about \emph{the} real closure of a given ordered field.
\end{remark}

\begin{corollary}\label[corollary]{corollary_conservativity_of_RCF_over_OR}
Every OR $\mathcal M$ can be embedded into a RCF, namely, the real closure of the ordered fraction field of $\mathcal M$. Hence, the theory $\RCF$ is $\forall$-conservative over the theory $\mathsf{OR}$. \qed
\end{corollary}

\begin{theorem}[see, for instance, \cite{marker}]\label{theorem_RCF_admits_QE_and_complete}
The theory $\RCF$ admits quantifier elimination and is complete.
\end{theorem}

\begin{remark}
    In the light of \cref{corollary_conservativity_of_RCF_over_OR} and \cref{theorem_RCF_admits_QE_and_complete}, in order to prove that a universal $\mathcal L_\OR$-sentence $\varphi$ is provable in $\mathsf{OR}$, it suffices to show that $\R \vDash \varphi$. We will use this well-known observation and the preceding facts freely throughout the paper.
\end{remark}

\subsection{Integer parts and Shepherdson's Theorem}

\begin{definition}
    Let $\mathcal M$ and $\mathcal R$ be ordered rings, $\mathcal M \subseteq \mathcal R$ and $\mathcal M$ is DOR. Then $\mathcal M$ is called an \textit{integer part of} $\mathcal R$ if for all $r \in R$ there is $m \in M$ such that $m \leq r < m + 1$. Notation: $\mathcal M \subseteq^{\IP} \mathcal R$.
\end{definition}

\begin{remark}
    Since $\mathcal M$ is discretely ordered, for every $r \in R$ its integer part is uniquely defined.
\end{remark}

\begin{theorem}\label{shepherdson_theorem_reformulated}
    Let $\mathcal{M}$ be a discretely ordered ring. Then $\mathcal{M}^+ \vDash \mathsf{IOpen}$ iff there exists an ordered field $\mathcal{R}$ such that $\mathcal{M} \subseteq^{\IP} \mathcal{R}$ and $\mathcal{R} \vDash \RCF$.
\end{theorem}

\subsection{Extensions of $\mathsf{IOpen}$, exponential fields and $x^y$-integer parts}

\begin{remark}
    Here, $\exp$ stands for the unary base-2 exponentiation.
\end{remark}

\begin{definition}\label[definition]{def_generalized_bernoulli}
    For a positive integer $n \in \N$, define a $\mathcal L_{\OSR}(x^y)$-formula $\mathtt{Bern}_n$ to be the universal closure of 
    $$(y > 0 \wedge z > 0) \to \Big(y^x z^n \geq  \sum_{k = 0}^n {x \choose k} (y - z)^k z^{x + n - k}\Big).$$
    Here, ${x \choose k}$ denotes $\frac{x (x - 1) \dots (x - k + 1)}{k!}$. Clearly, this formula can be written as a purely $\mathcal L_{OSR}(x^y)$-formula without using subtraction or rational coefficients.
\end{definition}

\begin{remark}
    We will refer to these inequalities as the \emph{generalized Bernoulli inequalities}. These can be written informally as 
    $$(y > 0 \wedge z > 0) \to  \Big (\Big(\frac{y}{z}\Big)^x \geq \sum_{k = 0}^n {x \choose k} \big(\frac{y}{z} - 1 \big)^k \Big),$$
    and for $n = 1$ this is exactly the usual Bernoulli inequality. Moreover, it is easy to see that, for an odd $n \in \N$, $\mathtt{Bern}_n$ can be proved by induction on $x$. Such a proof can be formalized in the theory $\mathsf{IOpen(x^y)}$ of quantifier-free induction in the language $\mathcal L_{\OSR}(x^y)$ (cf. \cite[Proposition 3.12]{kovalyov2026}). 
\end{remark}

\begin{definition}[see \cite{kovalyov2026}]
    $\mathsf{T_{x^y}}$ is a theory in the language $\mathcal{L}_{\OSR}(x^y)$, consisting of the following axioms:
\begin{enumerate}
    \item[(T1)] $x^0 = 1$,
    \item[(T2)] $x^1 = x$,
    \item[(T3)] $1^x = 1$,
    \item[(T4)] $x^{y + z} = x^y \cdot x^z$,
    \item[(T5)] $(x \cdot y)^z = x^z \cdot y^z$,
    \item[(T6)] $(x^y)^z = x^{yz}$,
    \item[(T7)] $(x > 1) \to (y < z \leftrightarrow x^y < x^z)$,
    \item[(T8)] $(x > 0) \to (y < z \leftrightarrow y^x < z^x)$,
    \item[(T9)] $(x > 0) \to \exists y \ (2^y \leq x < 2^{y + 1})$,
    \item[(T10)] $(y > 0) \to \exists z \ (z^y \leq x < (z + 1)^y)$,
    \item[(T11)] $\mathtt{Bern}_1$.
\end{enumerate}
\end{definition}

\begin{definition}
    $\Txygen$ is a theory in the language $\mathcal{L}_{\OSR}(x^y)$, consisting of $\Txy$ together with the axiom scheme 
    $$\mathtt{Bern}_n, \quad \text{for every odd } n \in \N.$$
\end{definition}

\begin{remark}
    The superscript $\mathsf{gen}$ in $\Txygen$ is supposed to mean ``generalized Bernoulli inequalities''. 
\end{remark}

Also, we will need the following definitions.

\begin{definition}
    $\EF$ is a theory in the language $\mathcal{L}_{\OR}(\exp)$, consisting of the theory $\mathsf{OF}$ and the following axioms:
    \begin{enumerate}[start=0,label={(EF\arabic*)}]
        \item $\exp(x) > 0$;
        \item $\exp(x + y) = \exp(x)\exp(y)$;
        \item $(x < y) \to (\exp(x) < \exp(y))$;
        \item $(x > 0) \to \exists y(x = \exp(y))$.
    \end{enumerate}
    Models of $\EF$ will be called \emph{exponential fields}.
\end{definition}

\begin{remark}
    It is not very hard to show that in fact (EF0) is provable in $\OF$ + (EF1)--(EF2).
\end{remark}

We will often denote exponential fields as $(\mathcal F, \exp)$, where $\mathcal F$ is an ordered field. We also denote by $\log$ the function $\exp^{-1}\colon F^{>0} \to F$. The standard examples of exponential fields are $\R_{\exp} := (\R, e^x)$ and $(\R, 2^x)$, where $\R$ denotes the ordered field of the real numbers. 

For $n \in \N$, we set $E_n(x) := \sum_{k=0}^n \frac{x^k}{k!}$ for convenience.
\begin{definition}[\cite{Dahn1983}]
    $\Ttwo$ is a theory in the language  $\mathcal L_{\OR}(\exp)$, consisting of $\EF$ and the axiom scheme 
    $$\forall x \ \Big(\exp(x) \geq E_n(x) \Big), \quad \text{ for every odd } n \in \N.$$
\end{definition}

\begin{remark}
    The definition of $\Ttwo$ in \cite{Dahn1983} does not contain the axiom (EF3). However, \cite[Corollary 39]{Dahn1983} implies that each model of $\Ttwo$ without the axiom (EF3) can be extended to a model of $\Ttwo$ including (EF3). Hence, (EF3) does not affect the universal consequences of $\Ttwo$, which are the focus of this paper.
\end{remark}

\begin{definition}\label[definition]{def_x^y}
    Given an exponential field $(\mathcal F, \exp)$ we define a function $x^y\colon F \times F \to F$ in the following (obvious) way:
    \begin{itemize}
        \item if $x > 0$, then $x^y := \exp(y \log x)$;
        \item $0^0 := 1$;
        \item in other cases, $x^y := 0$.
    \end{itemize}
\end{definition}

\begin{remark}
    In our definition, the function $x^y$ is total and is defined as $0$ even if $x < 0$ or $x = 0$ and $y < 0$.
\end{remark}

Clearly, $x^y$ is definable in the language $\mathcal L_{\OR}(\exp)$, so, we can use the corresponding function symbol in $\mathcal L_{\OR}(\exp)$ with no harm.

\begin{definition}\label[definition]{def_x^y_ip}
    Let $(\mathcal F, \exp)$ be an exponential field, $\mathcal M \subseteq \mathcal F$ be an ordered ring. Then $\mathcal M$ is called an \textit{$x^y$-integer part} of $(\mathcal F, \exp)$ if $\mathcal M \subseteq^{\IP} \mathcal F$ and $M^+$ is closed under $x^y$ (i.e. for all $n, m \in M^+$ we have $m^n \in M^+$). Notation: $\mathcal M \subseteq^{\IP}_{x^y} (\mathcal F, \exp)$.
\end{definition}

\begin{theorem}[{\cite[Theorem 4.26]{kovalyov2026}}]\label{theorem_kovalyov}
    Models of $\IOpen + \Txy$ are exactly the $x^y$-integer parts of models of $\RCF + \EF + \forall x \ \big( \exp(x) \geq 1 + x\big)$.
\end{theorem}

\begin{theorem}[{\cite[Corollary 34]{Dahn1983}}]\label{theorem_RCF+T2_is_conservative_over_T2}
    Every model of $\Ttwo$ can be embedded into a model of $\RCF + \Ttwo$. Hence, the theory $\RCF + \Ttwo$ is $\forall$-conservative over the theory $\Ttwo$. 
\end{theorem}

In \cref{section_universal_fragment}, we will use the following result freely. 

\begin{theorem}[{follows from \cite[Corollary 4.11]{vandendries:1984}}]
    If $p(x, y) \in \Z[x, y]$ and $p(x, y) \ne 0$, then $p(x, e^x)$ has finitely many roots in $\R$.
\end{theorem}

\section{Consequences of $\Ttwo$}\label{section_universal_fragment}

In this section, we isolate a fragment of $\Th_\forall(\R_{\exp})$, which is provable in $\Ttwo$. 

\begin{theorem}\label{theorem_on_universal_fragment}
    \begin{enumerate}[start=1,label={\rm (\roman*)}]
        \item If $\theta(x, y, \vec z)$ is a quantifier-free $\mathcal L_{\OR}$-formula such that $$\R_{\exp} \vDash \forall x \forall \vec z \ \theta(x, \exp(x), \vec z),$$
        then $$\Ttwo \vdash \forall x \forall \vec z \ \theta(x, \exp(x), \vec z).$$

        \item If $\varphi(x, y)$ is an $\mathcal L_{\OR}$-formula such that $$\R_{\exp} \vDash \forall x \ \varphi(x, \exp(x)),$$
        then $$\RCF + \Ttwo \vdash \forall x \ \varphi(x, \exp(x)).$$
    \end{enumerate}
\end{theorem}

Note that unlike item (i), item (ii) places no restriction on the quantifier complexity of $\varphi$. The key ingredient in the proof of \cref{theorem_on_universal_fragment} is the following proposition.

\begin{proposition}\label[proposition]{proposition_on_universal_fragment}
    If $\theta(x, y)$ is a quantifier-free $\mathcal L_{\OR}$-formula such that $$\R_{\exp} \vDash \forall x \ \theta(x, \exp(x)),$$
    then $$\Ttwo \vdash \forall x \ \theta(x, \exp(x)).$$
\end{proposition}

\begin{proof}[Proof of \cref{theorem_on_universal_fragment} from \cref{proposition_on_universal_fragment}.]
    \begin{enumerate}[(i)]
        \item Let $\theta(x, y, \vec z)$ be a quantifier-free $\mathcal L_{\OR}$-formula such that $$\R_{\exp} \vDash \forall x \forall \vec z \ \theta(x, \exp(x), \vec z).$$
        By quantifier elimination in $\RCF$, there is a quantifier-free $\mathcal L_{\OR}$-formula $\theta'(x, y)$ such that 
        $$\RCF \vdash \forall \vec z \ \theta(x, y, \vec z) \leftrightarrow \theta'(x, y).$$
        It follows that
        $$\R_{\exp} \vDash \forall x \ \theta' (x, \exp(x)).$$
        By \cref{proposition_on_universal_fragment},
        $$\Ttwo \vdash \forall x \ \theta' (x, \exp(x))$$
        and, therefore,
        $$\RCF + \Ttwo \vdash \forall x \forall \vec z \ \theta(x, \exp(x), \vec z).$$
        By \cref{theorem_RCF+T2_is_conservative_over_T2}, since the sentence $\forall x \forall \vec z \ \theta(x, \exp(x), \vec z)$ is purely universal, we have 
        $$\Ttwo \vdash \forall x \forall \vec z \ \theta(x, \exp(x), \vec z).$$

        \item Similar to the previous item.
    \end{enumerate}
\end{proof}

It remains to prove \cref{proposition_on_universal_fragment}. The proof of \cref{proposition_on_universal_fragment} requires a series of preparatory lemmas. The key idea of the proof is to approximate exponential terms by polynomials within $\Ttwo$.

\begin{lemma}\label[lemma]{lemma_for_E_2n+1_approx}
    For any $B \in \N$ and $q \in \Q^{>0}$ there is $n_0 \in \N$ such that for all $n \geq n_0$,
    $$\OF \vdash \forall x \in [-B, B] \ \Big(0 \leq \frac{1}{E_{2n + 1}(-x)} - E_{2n + 1}(x) < q \Big).$$
\end{lemma}

\begin{proof}
    By the remark after \cref{corollary_conservativity_of_RCF_over_OR}, it is sufficient to prove the lemma for $\R$. First note that 
    $E_{n}(x) \rightrightarrows \exp(x)$ on $[-B, B]$. Hence, $E_{n}(-x) \rightrightarrows \exp(-x)$ and $\frac{1}{E_{n}(-x)} \rightrightarrows \exp(x)$, and so there is $n_0$ such that 
    $$\left|E_{n}(x) - \exp(x)\right| < \min(q, \exp(-B))/2 \quad \text{ and } \quad \left | \frac{1}{E_{n}(-x)} - \exp(x) \right| < \min(q, \exp(-B))/2$$ for all $x \in [-B, B]$ and $n \geq n_0$. Consequently, 
    $$E_{n}(x) > \exp(x) - \exp(-B)/2 \geq  \exp(-B)/2 > 0$$
    and, by the triangle inequality, $$\left | \frac{1}{E_{n}(-x)} - E_n(x) \right| \leq \left|E_{n}(x) - \exp(x)\right| + \left | \frac{1}{E_{n}(-x)} - \exp(x) \right| < q/2 + q/2 = q$$ 
    for all $x \in [-B, B]$ and $n \geq n_0$. Therefore, for $n \geq n_0$ and $x \in [-B, B]$, we have 
    $$E_{2n + 1}(x) \leq \exp(x) \leq \frac{1}{E_{2n + 1}(-x)}$$
    since $E_{2n+1}(-x) > 0$.
    Hence, $0 \leq \frac{1}{E_{2n + 1}(-x)} - E_{2n + 1}(x) < q$ for all $x \in [-B, B]$ and $n \geq n_0$.
\end{proof}

\begin{lemma}\label[lemma]{lemma_approx_exp}
    For every $B \in \N$ and $q \in \Q^{>0}$ there exists $n_0 \in \N$ such that for all $n \geq n_0$ we have $$\Ttwo \vdash \forall x \in [-B, B] \ \Big(0 \leq \exp(x) - E_{2n + 1}(x) < q \Big).$$
\end{lemma}

\begin{proof}
    Easy consequence of \cref{lemma_for_E_2n+1_approx}.
\end{proof}

\begin{lemma}\label[lemma]{lemma_ineq_for_exp_in_T_2}
    $\Ttwo \vdash \forall x  \ \Big(-\frac{1}{2} < x < \frac{1}{2} \to |\exp(x) - 1| \leq 2|x| \Big).$
\end{lemma}

\begin{proof}
    We argue in $\Ttwo$. Let $0 < x < \frac{1}{2}$. First, we note that $\frac{1}{1-x} < 1 + 2x$, since
    \begin{align*}
        \frac{1}{1-x} < 1 + 2x \ &\iff \ 1 < 1 + x - 2x^2 \\
        & \iff \ 0 < x(1 - 2x)
    \end{align*}
    and the latter inequality holds. Since $\exp(-x) \geq 1 - x$, we obtain that 
    $$\exp(x) \leq \frac{1}{1 - x} \leq 1 + 2x.$$
    Then, $|\exp(x) - 1| = \exp(x) - 1 \leq 2x = 2|x|$, as required.

    Now let $-\frac{1}{2} < x \leq 0$. Then $|\exp(x) - 1| = 1- \exp(x) \leq 1 - (1 + x) = - x = |x| \leq 2|x|$, as required.
\end{proof}

\begin{corollary}\label[corollary]{corollary_on_exp(1)}
    For all $n \in \N^{>0}$, $\Ttwo \vdash \exp(n) < 5^n$.
\end{corollary}

\begin{remark}
    Of course, tighter estimates are provable in $\Ttwo$, but this one is sufficient for our purposes. 
\end{remark}

\begin{proof}
    We argue in $\Ttwo$. By \cref{lemma_ineq_for_exp_in_T_2}, we have $\exp(\frac{1}{3}) \leq 1 + \frac{2}{3} = \frac{5}{3}$ and, hence, $\exp(1) \leq \left(\frac{5}{3}\right)^3 = \frac{125}{27} < 5$. By induction we obtain $ \exp(n) < 5^n$. 
\end{proof}

\begin{lemma}\label[lemma]{lemma_on_boundedness}
    For any $\mathcal L_{\OR}(\exp)$-term $t(x)$ and $B \in \N$, there exists $C \in \N$ such that $$\Ttwo \vdash \forall x \in [-B, B] \ \Big(|t(x)| < C \Big).$$
\end{lemma}

\begin{proof}
    Trivial induction on $t(x)$, the case of $t(x) = \exp(t_1(x))$ is treated using \cref{corollary_on_exp(1)}.
\end{proof}

\begin{lemma}\label[lemma]{lemma_approx_for_terms_in_T_2}
    For every $B \in \N$, $q \in \Q^{>0}$, and an $\mathcal L_{OR}(\exp)$-term $t(x)$ there exists a polynomial $p(x) \in \Q[x]$ such that $$\Ttwo \vdash \forall x \in [-B, B] \ \Big(|t(x) - p(x)| < q \Big).$$
\end{lemma}

\begin{proof}
    Let us fix $B \in \N$. We proceed by induction on $t$. The base cases of a constant or $t(x) = x$ are trivial.

    Let $t(x) = t_1(x) + t_2(x)$ and $q \in \Q^{>0}$. By the induction hypothesis, there exist polynomials $p_1(x), p_2(x) \in \Q[x]$ such that, for $i = 1, 2$,
    $$\Ttwo \vdash \forall x \in [-B, B] \ \Big(|t_i(x) - p_i(x)| < \frac{q}{2} \Big).$$
    Clearly, for $p(x) := p_1(x) + p_2(x)$, we have 
    $$\Ttwo \vdash \forall x \in [-B, B] \ \Big(|t(x) - p(x)| < q \Big).$$

    The case of $t(x) = -t_1(x)$ is trivial.

    Let $t(x) = t_1(x) t_2(x)$ and $q \in \Q^{>0}$. By \cref{lemma_on_boundedness}, there exists $C\in \N$ such that 
    $$\Ttwo \vdash \forall x \in [-B, B] \ \Big(|t_i(x)| < C\Big),$$
    for $i = 1, 2$. By the induction hypothesis, there exist $p_1, p_2 \in \Q[x]$ such that, for $i = 1,2$,
    $$\Ttwo \vdash \forall x \in [-B, B] \ \Big(|t_i(x) - p_i(x)| < \min \left(\frac{q}{2(C + 1)}, 1\right)\Big).$$
    Clearly, for $i = 1,2$,
    $$\Ttwo \vdash \forall x \in [-B, B] \ \Big(|p_i(x)| < |t_i(x)| + 1 < C + 1\Big).$$
    Then, for $p(x) := p_1(x) p_2(x)$, we have
    \begin{align*}
        \Ttwo \vdash \forall x \in [-B, B] \ \Big(|t_1(x) t_2(x) - p(x)| & \leq |t_1(x) t_2(x) - t_1(x) p_2(x)| + |t_1(x) p_2(x) - p_1(x) p_2(x)| \\
        & \leq C|t_2(x) - p_2(x)| + (C + 1) |t_1(x) - p_1(x)| < q\Big).
    \end{align*}
    
    Now let $t(x) = \exp(t_1(x))$ and $q \in \Q^{>0}$. By \cref{lemma_on_boundedness}, there exists $C \in \N^{>1}$ such that 
    $$\Ttwo \vdash \forall x \in [-B, B] \ \Big(| t_1(x)| < C\Big).$$
    By the induction hypothesis, there is a polynomial $p_1(x) \in \Q[x]$, such that
    $$\Ttwo \vdash \forall x \in [-B, B] \ \Big(|t_1(x) - p_1(x)| < \min\Big(\frac{q}{5^{C + 2}}, \frac{1}{2} \Big)\Big).$$
    In particular, we have
    $$\Ttwo \vdash \forall x \in [-B, B] \ \Big(| p_1(x)| < C + 1\Big).$$
    By \cref{lemma_approx_exp}, there exists $n \in \N$ such that $$\Ttwo \vdash \forall x \in [-C - 1, C + 1] \ \Big(0 \leq \exp(x) - E_{2n + 1}(x) < \frac{q}{2} \Big).$$
     
    Hence, for $p(x) := E_{2n + 1}(p_1(x)) $, we have 
    \begin{align*}
        \Ttwo \vdash \forall x \in [-B, B] \ \Big(|t(x) - p(x)| &\leq |\exp(t_1(x)) - \exp(p_1(x)) | + |\exp(p_1(x)) - E_{2n + 1}(p_1(x))| \\
        & = \exp(p_1(x))|\exp(t_1(x) - p_1(x)) - 1| + |\exp(p_1(x)) - E_{2n + 1}(p_1(x))| \\
        & \leq 5^{C + 1 } \cdot 2|t_1(x) - p_1(x)| + \frac{q}{2} < q
        \Big).
    \end{align*}
    Here in the last line we used  \cref{lemma_ineq_for_exp_in_T_2} and \cref{corollary_on_exp(1)}.
\end{proof}

\begin{lemma}\label[lemma]{lemma_provability_of_positivity_on_segment}
    Every true sentence of the form $\forall x \in [l, r] \ \Big( t(x) > 0 \Big)$, where $t(x)$ is an $\mathcal L_{\OR}(\exp)$-term and $l, r \in \Q$, is provable in $\Ttwo$.
\end{lemma}

\begin{proof}
    Denote by $m$ the least value of $t(x)$ on $[l, r]$ in $\R$ (which is positive). Choose some rational $q \in (0, m)$.  By \cref{lemma_approx_for_terms_in_T_2}, there exists a polynomial $p(x) \in \Q[x]$ such that 
    $$\Ttwo \vdash \forall x \in [l, r] \ \Big (|t(x) - p(x)| < \frac{q}{2} \Big).$$ 
    Then $\R \vDash \forall x \in [l, r] \ \Big(p(x) > \frac{q}{2} \Big)$ and, hence, $\OF \vdash \forall x \in [l, r] \ \Big(p(x) > \frac{q}{2} \Big)$. So, we have 
    $$\Ttwo \vdash \forall x \in [l, r] \ \Big(t(x) > p(x) - \frac{q}{2} > 0 \Big).$$
\end{proof}

\begin{lemma}\label[lemma]{lemma_exp_dominates_polynomial}
    For every polynomial $p(x) \in \Z[x]$ and $q \in \Q^{>0}$ there exists $N \in \N$ such that 
    $$\Ttwo \vdash \forall x > N \ \left(\left|\frac{p(x)}{\exp(x)}\right| < q\right).$$
\end{lemma}

\begin{proof}
    Let $p(x) \in \Z[x]$ and $q \in \Q^{>0}$. Denote by $m$ the degree of $p(x)$. Since $\frac{p(x)}{E_{2m + 1}(x)} \to 0$ as $x \to +\infty$ in $\R$, there is $N \in \N$ such that $\R \vDash \forall x > N \ \left(\left|\frac{p(x)}{E_{2m + 1}(x)}\right| < q\right)$. Hence, since $\forall x > N \ \left(\left|\frac{p(x)}{E_{2m + 1}(x)}\right| < q\right)$ is an $\mathcal L_{\OR}$-sentence,
    $$\Ttwo \vdash \forall x > N \ \left(\left|\frac{p(x)}{\exp(x)}\right| < \left|\frac{p(x)}{E_{2m+1}(x)}\right| < q\right).$$
\end{proof}

\begin{lemma}\label[lemma]{lemma_provability_of_positivity_on_R_ray}
    Every true sentence of the form $\forall x \geq r \ \Big(p(x, \exp(x)) > 0\Big)$, where $p(x, y) \in \Z[x, y]$ and $r \in \Q$, is provable in $\Ttwo$. 
\end{lemma}

\begin{proof}
    Let us fix such a $p(x, y) \in \Z[x, y]$ and write it as 
    $$y^n p_n(x) + \dots + y p_1(x) + p_0(x)$$
    for certain $p_n(x), \dots, p_0(x) \in \Z[x]$. The case of $n = 0$ is trivial, so consider the case $n > 0$. Denote $\hat p(x) := p(x, \exp(x))$ for short.
    We have $\hat p(x) = \exp(n x) (p_n(x) + \exp(-x) p_{n - 1}(x) + \dots + \exp(- n x) p_0(x))$. Considering a sufficiently large $x$ one can see that the leading coefficient of $p_n(x)$ is positive. Write $p_n(x)$ as $a_m x^m +  \tilde p_n(x)$ where $a_m > 0$ and $\deg \tilde p_n < \deg p_n$. Then 
    $$\hat p(x) = \exp(n x) x^m (a_m + \frac{\tilde p_n(x)}{x^m} + \frac{\exp(-x) p_{n - 1}(x) + \dots + \exp(- n x) p_0(x)}{x^m}).$$
    By \cref{lemma_exp_dominates_polynomial}, there is an $N \in \N$, $N > r$, such that 
    $$\Ttwo \vdash \forall x > N \ \Big(\left|\frac{\tilde p_n(x)}{x^m} + \frac{\exp(-x) p_{n - 1}(x) + \dots + \exp(- n x) p_0(x)}{x^m} \right| < \frac{a_m}{2} \Big).$$
    Hence, $$\Ttwo \vdash \forall x > N \ \Big(\hat p(x) > \frac{a_m \exp(n x) x^m}{2} > 0 \Big).$$
    \cref{lemma_provability_of_positivity_on_segment} implies that 
    $$\Ttwo \vdash \forall x \in [r, N] \ \Big(\hat p(x) > 0 \Big)$$
    and, finally, 
    $$\Ttwo \vdash \forall x \geq r \ \Big(\hat p(x) > 0 \Big).$$
\end{proof}

\begin{lemma}\label[lemma]{lemma_provability_of_positivity_on_R_negative_ray}
    Every true sentence of the form $\forall x \leq r \ \Big(p(x, \exp(x)) > 0\Big)$, where $p(x, y) \in \Z[x, y]$ and $r \in \Q$, is provable in $\Ttwo$. 
\end{lemma}

\begin{proof}
    Let us fix such a $p(x, y) \in \Z[x, y]$ and write it as 
    $$y^n p_n(x) + \dots + y p_1(x) + p_0(x)$$
    for certain $p_n(x), \dots, p_0(x) \in \Z[x]$.  Then
    \begin{align*}
        \Ttwo \vdash \forall x \leq r \ \Big(p(x, \exp(x)) > 0\Big) & \leftrightarrow \forall x \geq -r \ \Big(p(-x, \exp(-x)) > 0\Big) \\ 
        & \leftrightarrow \forall x \geq -r \  \Big(\exp(nx)p(-x, \exp(-x)) > 0 \Big) \\
        & \leftrightarrow \forall x \geq -r \ \Big(p_n(-x) + \dots + \exp((n - 1)x) p_1(-x) + \exp(nx)p_0(-x) > 0\Big).
    \end{align*}
    Since the latter sentence is true, by \cref{lemma_provability_of_positivity_on_R_ray}, it is provable in $\Ttwo$. Consequently, \begin{align*}
        \Ttwo \vdash \forall x \leq r \ \Big(p(x, \exp(x)) > 0\Big).
    \end{align*}
\end{proof}

We will use the following fact.

\begin{lemma}[{\cite[Lemma 3]{Wilkie1997}}]\label[lemma]{lemma_wilkie}
    Let $\alpha \in \R\setminus\{0\}$. Then the ideal
    $$I_\alpha \ := \ \{p \in \Z[x, y] \mid p(\alpha, e^\alpha) = 0\}$$
    is principal and, moreover, if $I_\alpha = (p_0)$ for some $p_0 \ne 0$, then $\big(p_0(x, e^x)\big)'(\alpha) \ne 0$ (i.e., $\alpha$ is a nonsingular zero of $p_0(x, e^x)$). 
\end{lemma}

\begin{corollary}\label[corollary]{corollary_from_lemma_wilkie}
    If $p \in \Z[x, y]$ is irreducible and $\alpha \in \R\setminus\{0\}$ is such that $p(\alpha, e^\alpha) = 0$, then $p(x, e^x)$ changes its sign at $\alpha$. 
\end{corollary}

\begin{proof}
    Since $p$ is irreducible and $p(\alpha, e^\alpha) = 0$, we have $I_\alpha = (p)$. By \cref{lemma_wilkie}, $\big(p(x, e^x)\big)'(\alpha) \ne 0$, so $p(x, e^x)$ is strictly monotone in a neighbourhood of $\alpha$ and therefore changes sign there.
\end{proof}

\begin{lemma}\label[lemma]{lemma_for_quantifier_free_formulas}
    Let $\theta(\vec x)$ be a quantifier-free $\mathcal L_{\OR}$-formula. Then $\theta(\vec x)$ is equivalent in $\OF$ to a conjunction of the formulas of the form
    $$\bigvee_{i \in I} \big(p_i(\vec x) \ \ \epsilon_i \ \ 0 \big) $$
    where $p_i(\vec x)\in \Z[\vec x]$, $i \in I$, are nonconstant and irreducible, $\epsilon_i \in \{<, \leq, =, \ne\}$, and, moreover, $p_i(\vec x) \nmid p_j(\vec x)$ for $i \ne j$ (the empty conjunctions and disjunctions are allowed).
\end{lemma} 

\begin{proof}
    Let $\theta(\vec x)$ be a quantifier-free $\mathcal L_{\OR}$-formula. By taking $\theta(\vec x)$ to a conjunctive normal form, we obtain that $\theta(\vec x)$ is equivalent to a formula of the form
    $$\bigwedge_{i}  \bigvee_j \big(p_{i, j}(\vec x) \ \ \delta_{i, j} \ \ 0\big),$$
    where $\delta_{i, j} \in \{=, \ne, <,\leq \}$ and $p_{i, j}(\vec x) \in \Z[\vec x]$. Further, $p(\vec x) \ne 0$ is equivalent in $\OF$ to $\big(p(\vec x) < 0 \big) \vee (-p(\vec x) < 0)$ and $p(\vec x) \leq 0$ is equivalent to $\big(p(\vec x) < 0 \big) \vee \big(p(\vec x) = 0\big)$, so one may assume that $\delta_{i, j} \in \{=, <\}$. Next, since $\Z[\vec x]$ is a UFD, every $p(\vec x) \in \Z[\vec x]$ can be decomposed into a product of irreducible polynomials and, if $p(\vec x) = p_1(\vec x) \dots p_n(\vec x)$, then $p(\vec x) = 0$ is equivalent in $\OF$ to $\bigvee\limits_{i = 1}^n \big(p_i(\vec x) = 0 \big)$ and $p(\vec x) < 0$ is equivalent in $\OF$ to $$\bigvee\limits_{I \subseteq \{1, \dots, n\}, \ |I| \text{ is odd}} \Big(\bigwedge_{i \in I} \big(  p_i(\vec x) < 0 \big) \wedge \bigwedge_{j \notin I} \big(  p_j(\vec x) > 0 \big) \Big).$$
    Applying distributivity of the conjunction and disjunction, we may assume that each of the conjuncts of $\theta(\vec x)$ has the form
    $$\bigvee_i \big(p_{i}(\vec x) \ \ \sigma_i \ \ 0\big), \quad (*)$$
    where all of $p_i(\vec x) \in \Z[\vec x]$ are irreducible and nonconstant (constant polynomials yield either $\top$ or $\bot$ within $\OF$), and $\sigma_i \in \{<, >, =\}$. By multiplying by $-1$ if needed, one may assume that the leading coefficients of all $p_i(\vec x)$ are positive. If $p_i(\vec x) \mid p_j(\vec x)$ for some $i, j$, then, by irreducibility, either $p_i(\vec x) = p_j(\vec x)$ or $p_i(\vec x) = -p_j(\vec x)$, but the latter case is impossible since the leading coefficients are positive.

    Now, let $p(\vec x) \in \Z[\vec x]$ be an irreducible nonconstant polynomial which occurs in the disjunction $(*)$. No other multiple of $p(\vec x)$ occurs in $(*)$. Each of the formulas 
    $$p(\vec x) = 0, \quad p(\vec x) < 0, \quad p(\vec x) > 0$$
    may occur or not in $(*)$ (seven possibilities in all), let us group all of them into a separate disjunction $(**)$ of one, two, or three formulas. A straightforward case analysis shows that every such a disjunction $(**)$ is equivalent to one of the formulas
    $$p(\vec x) = 0, \quad p(\vec x) \ne 0, \quad p(\vec x) < 0, \quad p(\vec x) \leq 0, \quad -p(\vec x) < 0, \quad -p(\vec x) \leq 0, \quad \top,$$
    which completes the proof.
\end{proof}

\begin{lemma}\label[lemma]{lemma_for_nonzero_part}
    Let $\varphi$ be a true sentence of the form $\forall x > 0 \ \theta(x, \exp(x))$, where $\theta(x, y)$ is a quantifier-free $\mathcal L_{\OR}$-formula. Then, for any $q\in \Q^{>0}$, the sentence 
    $$\forall x \geq q \ \theta(x, \exp(x))$$
    is provable in $\Ttwo$. 
\end{lemma}

\begin{proof}
    Fix $q \in \Q^{>0}$. 
    By \cref{lemma_for_quantifier_free_formulas}, $\theta(x, y)$ is equivalent to a conjunction of formulas of the form
    $$\bigvee_{i \in I} \big(p_i(x, y) \ \ \epsilon_i \ \ 0 \big),$$
    where $p_i(x, y)\in \Z[x, y]$, $i \in I$, are nonconstant and irreducible, $\epsilon_i \in \{<, \leq, =, \ne\}$, and, moreover, $p_i(x, y) \nmid p_j(x, y)$ for $i \ne j$. Hence, it is sufficient to prove that if 
    $$\R_{\exp} \vDash \forall x > 0 \ \bigvee_{i \in I} \big(p_i(x, \exp(x)) \ \ \epsilon_i \ \ 0 \big),$$
    then 
    $$\Ttwo \vdash \forall x \geq q \ \bigvee_{i \in I} \big(p_i(x, \exp(x)) \ \ \epsilon_i \ \ 0 \big),$$
    where $p_i(x, y)$ and $\epsilon_i$ are such as above.
    
    Suppose that $\R_{\exp} \vDash \forall x > 0 \ \bigvee_{i \in I} \big(p_i(x, \exp(x)) \ \ \epsilon_i \ \ 0 \big)$. By taking $q$ small enough, we may assume that $q$ is not a root of $p_i(x, e^x)$ for any $i$. 
    Denote by $\alpha_1 < \dots < \alpha_m$ all the roots of $p_i(x, e^x)$, for $i \in I$, that are greater than $q$. Choose some rationals $q_1 \in (\alpha_1, \alpha_2)$, \dots, $q_{m - 1} \in (\alpha_{m - 1}, \alpha_m)$, $q_m \in (\alpha_m, +\infty)$, and set $q_0 := q$. We prove that 
    $$\Ttwo \vdash \forall x \in [q_j, q_{j + 1}] \ \bigvee_{i \in I} \big(p_i(x, \exp(x)) \ \ \epsilon_i \ \ 0 \big),$$
    for all $j < m$, and  
    $$\Ttwo \vdash \forall x \geq q_m \ \bigvee_{i \in I} \big(p_i(x, \exp(x)) \ \ \epsilon_i \ \ 0 \big),$$
    
    First, we treat the latter case, which is the easiest. Since there are no roots of $p_i(x, e^x)$ on $[q_m, +\infty)$, every $p_i(x, e^x)$ does not change its sign on $[q_m, +\infty)$. Hence, there exists $i$, such that either
    $$\R_{\exp} \vDash \forall x \geq q_m \ \big(p_i(x, \exp(x)) < 0 \big)$$
    and $\epsilon_i \in \{<, \leq, \neq \}$, or $$\R_{\exp} \vDash \forall x \geq q_m \ \big(p_i(x, \exp(x)) > 0 \big)$$
    and $\epsilon_i $ is $ \neq$. In either case, by \cref{lemma_provability_of_positivity_on_R_ray}, we have 
    $$\Ttwo \vdash \forall x \geq q_m \ \big(p_i(x, \exp(x))\ \ \epsilon_i \ \ 0 \big),$$
    which implies that 
    $$\Ttwo \vdash \forall x \in [q_m, +\infty) \ \bigvee_{i \in I} \big(p_i(x, \exp(x)) \ \ \epsilon_i \ \ 0 \big).$$

    Now let $j < m$. Consider $\alpha_{j + 1}$, it is a root of $p_k(x, e^x)$ for some $k$. We claim that this $k$ is unique. Suppose, aiming at a contradiction, there is $l \ne k$, such that $\alpha_{j + 1}$ is a root of $p_l(x, e^x)$. Then, by \cref{lemma_wilkie}, $p_k(x, y)$ and $p_l(x, y)$ have a nontrivial common divisor (namely, a generator of the ideal $I_{\alpha_{j + 1}}$), say $g(x, y)$. Since $p_k(x, y)$ is irreducible, $p_k(x, y) \mid g(x, y)$ and, hence, $p_k(x, y) \mid p_l(x, y)$, a contradiction. 

    This means that for $l \ne k$, the formula $\big( p_l(x, \exp(x))\ \ \epsilon_l \ \ 0 \big)$ does not change its truth value on $[q_j, q_{j + 1}]$ in $\R_{\exp}$. Suppose, there exists $l \ne k$ such that the formula $\big( p_l(x, \exp(x))\ \ \epsilon_l \ \ 0 \big)$ is true on $[q_j, q_{j + 1}]$. Since $p_l(x, e^x)$ has no roots on $[q_j, q_{j + 1}]$, similarly to the case of $j = m$, we have either
    $$\R_{\exp} \vDash \forall x \in [q_j, q_{j + 1}] \ \big ( p_l(x, \exp(x)) < 0\big )$$
    and $\epsilon_l \in \{<, \leq, \neq \}$, or $$\R_{\exp} \vDash \forall x \in [q_j, q_{j + 1}] \ \big ( p_l(x, \exp(x)) > 0\big )$$
    and $\epsilon_l $ is $ \neq$. In either case, by \cref{lemma_provability_of_positivity_on_segment}, we have 
    $$\Ttwo \vdash \forall x \in [q_j, q_{j + 1}] \ \big(p_l(x, \exp(x))\ \ \epsilon_l \ \ 0 \big).$$
    This implies the provability of the formula 
    $$\forall x \in [q_j, q_{j + 1}] \ \bigvee_{i \in I} \big(p_l(x, \exp(x)) \ \ \epsilon_l \ \ 0 \big)$$ in $\Ttwo$. 
    Now, consider the case when $\big( p_k(x, \exp(x))\ \ \epsilon_k \ \ 0 \big)$ is the only formula which is true in $[q_j, q_{j + 1}]$. But it is impossible, since $p_k(x, e^x)$ changes its sign at the point $\alpha_{j + 1}$ by \cref{corollary_from_lemma_wilkie}.

    Finally, combining all the intervals, we obtain that 
    $$\Ttwo \vdash \forall x \geq q \ \theta(x, \exp(x)).$$
\end{proof}

\begin{lemma}\label[lemma]{lemma_for_nonzero_part_2}
    Let $\varphi$ be a true sentence of the form $\forall x < 0 \ \theta(x, \exp(x))$, where $\theta(x, y)$ is a quantifier-free $\mathcal L_{\OR}$-formula. Then, for any $q \in \Q^{>0}$, the sentence 
    $$\forall x \leq -q \ \theta(x, \exp(x))$$
    is provable in $\Ttwo$. 
\end{lemma}

\begin{proof}
    Apply \cref{lemma_for_nonzero_part} to the formula $\theta(-x, \exp(-x))$, using the substitution $x \mapsto -x$ as in the proof of \cref{lemma_provability_of_positivity_on_R_negative_ray}.
\end{proof}

The aim of the next several lemmas is to approximate terms of the form $p(x, \exp(x))$, $p(x, y) \in \Z[x, y]$, by polynomials in a neighbourhood of $0$ within $\Ttwo$.

\begin{lemma}\label[lemma]{lemma_for_E_2n+1_Taylor}
    For any $n \in \N$ there exists $N \in \N$ such that 
    $$\OF \vdash \forall x \in \left[-\frac{1}{2}, \frac{1}{2} \right] \ \Big(0 \leq \frac{1}{E_{2n + 1}(-x)} - E_{2n + 1}(x) \leq N |x|^{2n + 2} \Big).$$
\end{lemma}

\begin{proof}
    By the remark after \cref{corollary_conservativity_of_RCF_over_OR}, it is sufficient to prove the lemma for $\R$. One can show by induction on $n$ that
    $$\R \vDash \forall x \in \left[-\frac{1}{2}, \frac{1}{2} \right] \ \Big(E_{n}(x) > 0 \Big),$$
    for all $n \in \N$. Fix $n \in \N$. For $x \in \left[-\frac{1}{2}, \frac{1}{2} \right]$, we have $$E_{2n + 1}(x) \leq \exp(x) \leq \frac{1}{E_{2n + 1}(-x)} $$
    since $E_{2n + 1}(-x) > 0$ and, hence, $0 \leq \frac{1}{E_{2n + 1}(-x)} - E_{2n + 1}(x)$. 
    Next,
    $$\frac{1}{E_{2n + 1}(-x)} - E_{2n + 1}(x) = \frac{1 - E_{2n + 1}(x) E_{2n + 1}(-x)}{E_{2n + 1}(-x)};$$
    we argue that $1 - E_{2n + 1}(x) E_{2n + 1}(-x)$ has vanishing coefficients of $x^k$ for $k \leq 2n + 1$. Indeed, let us calculate them for $k \in \{1, \dots, 2n + 1\}$ (the free coefficient is clearly zero):
    $$-\sum\limits_{i = 0}^k \frac{1}{i!} \cdot \frac{(-1)^{k - i}}{(k - i)!} = -\frac{1}{k!}(1 - 1)^k = 0$$
    (here we used the Binomial formula). Hence, $1 - E_{2n + 1}(x) E_{2n + 1}(-x)$ is of the form $x^{2n + 2} p(x)$ for some $p(x) \in \Q[x]$, $\deg p = 2 n$. 
    Now, denote by $M_1$ the sum of the absolute values of coefficients of $p(x)$, denote $M_2 :=\min\limits_{-1/2 \leq x \leq 1/2} E_{2n + 1}(-x) $ (we have $M_2 > 0$) and set $N := \left[\frac{M_1}{M_2}\right] + 1$. Then, for $x \in \left[-\frac{1}{2}, \frac{1}{2} \right]$, we have
    $$\left | \frac{1}{E_{2n + 1}(-x)} - E_{2n + 1}(x)  \right| = \left | \frac{x^{2n + 2} p(x)}{E_{2n + 1}(-x)} \right | \leq \frac{M_1}{M_2} |x|^{2n + 2} \leq N|x|^{2n + 2},$$
    as required.
\end{proof}

\begin{lemma}\label[lemma]{lemma_Taylor_exp_in_zero}
    For every $n \in \N$ there exists $N \in \N$ such that 
    $$\Ttwo \vdash \forall x \in \left[-\frac{1}{2}, \frac{1}{2} \right] \ \Big(0 \leq \exp(x) - E_{2n + 1}(x) \leq N |x|^{2n + 2} \Big).$$
\end{lemma}

\begin{proof}
    Follows from \cref{lemma_for_E_2n+1_Taylor}.
\end{proof}

\begin{lemma}\label[lemma]{lemma_taylor_for_terms_in_T_2}
    For every $n \in \N$ and an $\mathcal L_{\OR}$-term $t(x, y)$ there exist $p(x) \in \Q[x]$ and $N \in \N$ such that
    $$\Ttwo \vdash \forall x  \in \left[-\frac{1}{2}, \frac{1}{2} \right] \ \Big(|t(x, \exp(x)) - p(x)| \leq N |x|^n \Big).$$
\end{lemma}

\begin{proof}
    Induction on $t$. The base cases of a constant or $t(x, y) = x$ are trivial. The base case $t(x, y) = y$ is handled by \cref{lemma_Taylor_exp_in_zero}.

    Let $t(x, y) = t_1(x, y) + t_2(x, y)$. By the induction hypothesis, there are $p_1(x), p_2(x) \in \Q[x]$ and $N_1, N_2 \in \N$ such that
    $$\Ttwo \vdash \forall x \in \left[-\frac{1}{2}, \frac{1}{2} \right]  \ \Big(|t_i(x, \exp(x)) - p_i(x)| \leq N_i |x|^n \Big)$$
    for $i = 1, 2$. Set $N := N_1 + N_2$ and $p(x) := p_1(x) + p_2(x)$. Then,  by the triangle inequality, we have 
    $$\Ttwo \vdash \forall x \in \left[-\frac{1}{2}, \frac{1}{2} \right]  \ \Big(|t(x, \exp(x)) - p(x)| \leq N |x|^n \Big).$$

    The case of $t(x, y) = -t_1(x, y)$ follows immediately. 
    
    Let $t(x, y) = t_1(x, y) t_2(x, y)$. By the induction hypothesis, there are $p_1(x), p_2(x) \in \Q[x]$ and $N_1, N_2 \in \N$ such that
    $$\Ttwo \vdash \forall x \in \left[-\frac{1}{2}, \frac{1}{2} \right]  \ \Big(|t_i(x, \exp(x)) - p_i(x)| \leq N_i |x|^n \Big)$$
    for $i = 1, 2$. By \cref{lemma_on_boundedness}, there exist $C_1,C_2 \in \N$  such that 
    $$\Ttwo \vdash \forall x \in \left[-\frac{1}{2}, \frac{1}{2} \right] \ \Big(|t_1(x, \exp(x))| \leq C_1 \Big),$$
    $$\Ttwo \vdash \forall x \in \left[-\frac{1}{2}, \frac{1}{2} \right] \ \Big(|p_2(x)| \leq C_2 \Big).$$
    Let us set $p(x) := p_1(x) p_2(x)$ and $N := C_1 N_2 + C_2 N_1$. Now the following is provable in $\Ttwo$:
    \begin{align*}
        \forall x \in  \left[-\frac{1}{2}, \frac{1}{2} \right] \ \Big(&|t(x, \exp(x)) - p(x)| \\ & \leq |t_1(x, \exp(x))| \cdot |t_2(x, \exp(x)) - p_2(x)| + |p_2(x)| \cdot |t_1(x, \exp(x)) - p_1(x)| \\ & \leq N |x|^n \Big).
    \end{align*}
    This completes the induction.
\end{proof}

\begin{lemma}\label[lemma]{lemma_for_zero_neighbourhood_part_for_a_term}
    Let $q \in \Q^{>0}$ and $p(x, y) \in \Z[x, y]$ be such that the sentence $\forall x \in (0, q] \ \big(p(x, \exp(x)) > 0 \big)$ is true. Then
    $$\Ttwo \vdash \forall x \in (0, q] \ \big(p(x, \exp(x)) > 0 \big).$$
\end{lemma}

\begin{remark}
    The key difference between  \cref{lemma_for_zero_neighbourhood_part_for_a_term} and \cref{lemma_provability_of_positivity_on_segment} is that in \cref{lemma_for_zero_neighbourhood_part_for_a_term} we allow $p(x, e^x)$ to have a root $x = 0$ on the segment $[0, q]$.
\end{remark}

\begin{proof}
    Consider the Taylor expansion of $p(x, e^x)$ in $\R$:
    $$p(x, e^x) \ = \ \sum_{k \geq n}a_k x^k,$$
    where $a_n \ne 0$ is the first nonzero coefficient and $n \in \N$. Clearly, $a_n > 0$, since $p(x, e^x)$ is positive on $(0, q]$. By \cref{lemma_taylor_for_terms_in_T_2}, there exist $s(x) \in \Q[x]$ and $N \in \N$ such that
    $$\Ttwo \vdash \forall x \in \left[-\frac{1}{2}, \frac{1}{2} \right] \ \Big(|p(x, \exp(x)) - s(x)| \leq N |x|^{n + 1} \Big).$$
    Since $\Ttwo$ is sound, the sentence above holds in $\R_{\exp}$. This implies that $s(x)$ has the same coefficients of $x^m$ as $\sum_{k \geq n}a_k x^k$ has, for $m \leq n$. Hence, 
    $s(x)$ has the form $a_n x^n + x^{n + 1} t(x)$ for some $t(x) \in \Q[x]$. Now, 
    $$\Ttwo \vdash \forall x \in \left[0, \frac{1}{2} \right] \ \Big(p(x, \exp(x)) \geq a_n x^n + x^{n + 1}(t(x) - N) = x^n \big(a_n + x(t(x) - N) \big) \Big).$$
    Choosing $q_0 \in \Q$, $0 < q_0 \leq q$, small enough, we obtain that 
    $$\Ttwo \vdash \forall x \in \left(0, q_0 \right] \ \Big(x^n \big(a_n + x(t(x) - N) \big) > 0 \Big)$$
    and, hence, 
    $$\Ttwo \vdash \forall x \in (0, q_0 ] \ \Big(p(x, \exp(x)) > 0 \Big).$$
    Since $p(x, e^x)$ has no roots on $[q_0, q]$ in $\R$, by \cref{lemma_provability_of_positivity_on_segment} we obtain
    $$\Ttwo \vdash \forall x \in [q_0, q ] \ \Big(p(x, \exp(x)) > 0 \Big)$$
    and, finally, 
    $$\Ttwo \vdash \forall x \in (0, q ] \ \Big(p(x, \exp(x)) > 0 \Big).$$
\end{proof}

\begin{lemma}\label[lemma]{lemma_for_zero_neighbourhood_part}
    Let $\varphi$ be a true sentence of the form $\forall x \geq 0 \ \theta(x, \exp(x))$, where $\theta(x, y)$ is a quantifier-free $\mathcal L_{\OR}$-formula. Then, there exists $q\in \Q^{>0}$, such that the sentence 
    $$\forall x \in [0, q] \ \theta(x, \exp(x))$$
    provable in $\Ttwo$. 
\end{lemma}

\begin{proof}
    First, note that for any $p(x, y) \in \Z[x, y]$ there exists $n \in \Z$ such that $\Ttwo \vdash p(0, 1) = n$ and every true atomic sentence of the form $n \ \epsilon \ 0$ with $\epsilon \in \{=, \ne, <, \leq\}$ is provable in $\Ttwo$. This observation shows that  $\theta(0, 1)$ is provable in $\Ttwo$. It remains to find a $q \in \Q^{>0}$ such that 
    $$\Ttwo \vdash \forall x \in (0, q] \ \theta(x, \exp(x)).$$
    
    As in \cref{lemma_for_nonzero_part}, it suffices to consider the case where $\theta(x, y)$ has the form
    $$\bigvee_{i \in I} \big(p_i(x, y) \ \ \epsilon_i \ \ 0 \big),$$
    where $p_i(x, y)\in \Z[x, y]$, $i \in I$, are nonconstant and irreducible, $\epsilon_i \in \{<, \leq, =, \ne\}$, and, moreover, $p_i(x, y) \nmid p_j(x, y)$ for $i \ne j$. 

    Choose $q \in \Q^{>0}$, $q \leq \frac{1}{2}$, such that $p_i(x, e^x)$ has no roots on $(0, q]$ for any $i \in I$ ($x = 0$ can be a root). Then $p_i(x, e^x)$ either is positive on $(0, q]$ or is negative on $(0, q]$, for $i \in I$. Hence, one may assume that $\epsilon_i $ is $ <$, since $p_i(x, e^x) = 0$ holds for no $x\in (0, q]$. We prove that
    $$\forall x \in (0, q] \ \theta(x, \exp(x))$$
    is provable in $\Ttwo$.

    Since $p_i(x, e^x)$ does not change its sign on $(0, q]$, for any $i \in I$, and $\forall x \in (0, q] \ \theta(x, \exp(x))$ is true in $\R_{\exp}$, there must exist $i \in I$ such that $\forall x \in (0, q] \ \big(p_i(x, \exp(x)) < 0 \big)$ is true in $\R_{\exp}$. By \cref{lemma_for_zero_neighbourhood_part_for_a_term}, we obtain that 
    $$\Ttwo \vdash \forall x \in (0, q] \ \big(p_i(x, \exp(x)) < 0 \big)$$
    and, hence, 
    $$\Ttwo \vdash \forall x \in (0, q] \ \theta(x, \exp(x)).$$

    Combining these two results, we obtain $$\Ttwo \vdash \forall x \in [0, q] \ \theta(x, \exp(x)),$$ as required.
\end{proof}

\begin{lemma}\label[lemma]{lemma_for_zero_neighbourhood_part_2}
    Let $\varphi$ be a true sentence of the form $\forall x \leq 0 \ \theta(x, \exp(x))$, where $\theta(x, y)$ is a quantifier-free $\mathcal L_{\OR}$-formula. Then there exists $q\in \Q^{>0}$ such that the sentence 
    $$\forall x \in [-q, 0] \ \theta(x, \exp(x))$$
    is provable in $\Ttwo$. 
\end{lemma}

\begin{proof}
    This follows from \cref{lemma_for_zero_neighbourhood_part} by the substitution $x \mapsto -x$, analogously to \cref{lemma_provability_of_positivity_on_R_negative_ray}.
\end{proof}

\begin{proof}[Proof of \cref{proposition_on_universal_fragment}.]
    Let $\theta(x, y)$ be a quantifier-free $\mathcal L_{\OR}$-formula such that
    $$\R_{\exp} \vDash \forall x \ \theta(x, \exp(x)).$$
    By \cref{lemma_for_zero_neighbourhood_part} and \cref{lemma_for_zero_neighbourhood_part_2}, there exist $q_1, q_2 \in \Q^{>0}$ such that 
    $$\Ttwo \vdash \forall x \in [-q_2, q_1] \ \theta(x, \exp(x)).$$
    Next, applying \cref{lemma_for_nonzero_part} with $q = q_1$, we obtain
    $$\Ttwo \vdash \forall x \geq q_1 \ \theta(x, \exp(x)).$$
    Similarly, applying \cref{lemma_for_nonzero_part_2} with $q = q_2$, we obtain
    $$\Ttwo \vdash \forall x \leq -q_2 \ \theta(x, \exp(x)).$$
    Hence
    $$\Ttwo \vdash \forall x\ \theta(x, \exp(x)),$$
    which completes the proof.
\end{proof}

The remaining part of this section is devoted to establishing a generalized form of the Bernoulli inequality in $\Ttwo$. 

\begin{lemma}\label[lemma]{lemma_for_generalized_Bernoulli}
    For any $n \in \N\setminus\{0\}$, the following inequalities hold in $\R$:
    \begin{enumerate}[start=1, label={\rm(\roman*)}]
        \item if $n$ is odd, then 
        $$\forall x > -1 \ \forall y > n \ \Big( (1+x)^n \sum_{k = 0}^n \frac{(y - n)^k \ln^k(1 + x)}{k!} \geq \sum_{k = 0}^n {y \choose k} x^k\Big);$$
        \item if $n$ is even, then 
        $$ \forall x \geq 0 \ \forall y > n \ \Big( (1+x)^n \sum_{k = 0}^n \frac{(y - n)^k \ln^k(1 + x)}{k!} \geq \sum_{k = 0}^n {y \choose k} x^k\Big),$$
        $$\forall x \in (-1, 0] \ \forall y > n \ \Big( (1+x)^n \sum_{k = 0}^n \frac{(y - n)^k \ln^k(1 + x)}{k!} \leq \sum_{k = 0}^n {y \choose k} x^k\Big).$$
    \end{enumerate}
\end{lemma}

\begin{proof}
    We prove (i) and (ii) simultaneously by induction on $n$. Denote for short
    $$P_n(x, y) \ := \ (1+x)^n \sum_{k = 0}^n \frac{(y - n)^k \ln^k(1 + x)}{k!} - \sum_{k = 0}^n {y \choose k} x^k.$$
    
    Let us proceed with the base case $n = 1$. Fix reals $x > - 1$ and $y > 1$. We have in $\R$
    \begin{align*}
        P_1(x, y)  \geq 0  &\iff \\
        (1 + x)(1 + (y - 1) \ln(1+x)) -1 - yx  \geq 0 &\iff \\
        y\big((1 + x)\ln(1 + x) - x \big) + x - (1 + x)\ln(1 + x) \geq 0 &\iff \\
        (y - 1)\big((1 + x)\ln(1 + x) - x \big) \geq 0 &\iff \\
        \ln(1 + x) \geq \frac{x}{1 + x} &\iff \\
        \frac{-x}{1 + x} \geq \ln \left( \frac{1}{1 + x} \right) &\iff \\
        e^{-1 + \frac{1}{1 + x}} \geq \frac{1}{1 + x} 
    \end{align*}
    and the latter is true.
    
    Now let us proceed with the inductive step. A direct computation shows, for a fixed $y$,
    $$P_{n + 1}(x, y)'_x = y P_{n}(x, y - 1) + (1 + x)^n\frac{(y - n - 1)^{n + 1} \ln^{n + 1}(1+x)}{n!}. \quad (*)$$
    
    Assume first that $n$ is odd and (i) holds. Fix $y > n + 1$. By $(*)$, we have that $P_{n + 1}(x, y)_x' \geq 0$ and, hence, $P_{n + 1}(x, y)$ is increasing in $x$ on $(-1, +\infty)$. Since $P_{n + 1}(0, y) = 0$, we obtain (ii) for $n + 1$. 

    Now assume that $n$ is even and (ii) holds. Fix $y > n + 1$. By $(*)$, $P_{n + 1}(x, y)'_x\geq 0$ for $x \geq 0$ and, hence, $P_{n + 1} (x, y)$ is increasing on $[0, +\infty)$. Since $P_{n + 1}(0, y) = 0$, we obtain that
    $$\forall x \geq 0 \ \Big(P_{n + 1}(x, y) \geq 0 \Big).$$
    A similar argument shows that $P_{n + 1} (x, y)$ is decreasing on $(-1, 0]$ and, hence, 
    $$\forall x \in (-1, 0] \ \Big(P_{n + 1}(x, y) \geq 0 \Big).$$
    This completes the induction.
\end{proof}

\begin{corollary}\label[corollary]{corollary_for_generalized_Bernoulli}
    For any $n \in \N\setminus\{0\}$, the following hold: 
    \begin{enumerate}[start=1, label={\rm(\roman*)}]
        \item if $n$ is odd, then 
        $$\Ttwo \vdash \forall x > -1 \ \forall y > n \ \Big( (1+x)^n \sum_{k = 0}^n \frac{(y - n)^k \log^k(1 + x)}{k!} \geq \sum_{k = 0}^n {y \choose k} x^k\Big);$$
        \item if $n$ is even, then 
        $$\Ttwo \vdash  \forall x \geq 0 \ \forall y > n \ \Big( (1+x)^n \sum_{k = 0}^n \frac{(y - n)^k \log^k(1 + x)}{k!} \geq \sum_{k = 0}^n {y \choose k} x^k\Big),$$
        $$\Ttwo \vdash \forall x \in (-1, 0] \ \forall y > n \ \Big( (1+x)^n \sum_{k = 0}^n \frac{(y - n)^k \log^k(1 + x)}{k!} \leq \sum_{k = 0}^n {y \choose k} x^k\Big).$$
    \end{enumerate}
\end{corollary}

\begin{proof}
    Fix $n \in \N\setminus\{0\}$. By substituting $x := e^{z} - 1$ in \cref{lemma_for_generalized_Bernoulli}, we obtain that the following holds in $\R$:
    \begin{enumerate}[start=1, label={\rm(\roman*)}]
        \item if $n$ is odd, then 
        $$\forall z \ \forall y > n \ \Big( e^{n z} \sum_{k = 0}^n \frac{(y - n)^k z^k}{k!} \geq \sum_{k = 0}^n {y \choose k} (e^z - 1)^k\Big);$$
        \item if $n$ is even, then 
        $$ \forall z \geq 0 \ \forall y > n \  \Big( e^{n z} \sum_{k = 0}^n \frac{(y - n)^k z^k}{k!} \geq \sum_{k = 0}^n {y \choose k} (e^z - 1)^k\Big),$$
        $$\forall z \leq 0 \ \forall y > n \  \Big( e^{n z} \sum_{k = 0}^n \frac{(y - n)^k z^k}{k!} \leq \sum_{k = 0}^n {y \choose k} (e^z - 1)^k\Big).$$
    \end{enumerate}
    By replacing $e^{n z}$ with $(e^z)^n$, applying \cref{theorem_on_universal_fragment}(i), and substituting $z := \log(1 + x)$, the conclusion follows.
\end{proof}

\begin{proposition}\label[proposition]{proposition_generalized_Bernoulli}
    For any odd $n \in \N$, 
    $$\Ttwo \vdash \forall x > - 1\ \forall y > n \ \Big( (1 + x)^y \geq \sum_{k = 0}^n {y \choose k} x^k \Big).$$
\end{proposition}

\begin{proof}
    By the axioms of $\Ttwo$, we have
    \begin{align*}
        \Ttwo \vdash \forall x > - 1\ \forall y > n \ \Big( (1 + x)^y = (1 + x)^n \exp((y-n) \log(1 + x)) \\ \geq (1+x)^n \sum_{k = 0}^n \frac{(y - n)^k \log^k(1 + x)}{k!}\Big).
    \end{align*}
    By \cref{corollary_for_generalized_Bernoulli}, we obtain that
    $$\Ttwo \vdash \forall x > - 1\ \forall y > n \ \Big( (1 + x)^y \geq \sum_{k = 0}^n {y \choose k} x^k \Big).$$
\end{proof}

\section{$x^y$-integer parts of $\RCF + \Ttwo$}\label{section_integer_parts_of_RCF_T2}

This section is devoted to the proof of the following result.

\begin{theorem}\label{theorem_x^y_integer_parts_of_RCF+T2}
    Let $\mathcal{M}$ be a discretely ordered ring and let $x^y:  M^+ \times M^+\to M^+$. Then $(\mathcal{M}^+, x^y)$ is a model of $\mathsf{IOpen} + \Txygen$ iff there exists an exponential field $(\mathcal{R}, \exp)$ such that $\mathcal{M} \subseteq^{\IP}_{x^y} (\mathcal{R}, \exp)$, $(\mathcal{R}, \exp) \vDash \RCF + \Ttwo$ and, moreover, the function $x^y$ coincides with a power function induced by $\exp$ (see \cref{def_x^y}).
\end{theorem}

\begin{proof}
    Fix a discretely ordered ring $\mathcal{M}$ and $x^y:  M^+ \times M^+\to M^+$.
    
    First, we show the backward implication, which is simpler. Let $(\mathcal R, \exp)$ be such that  $\mathcal{M} \subseteq^{\IP}_{x^y} (\mathcal{R}, \exp)$, $(\mathcal{R}, \exp) \vDash \RCF + \Ttwo$ and the function $x^y$ coincides with a power function induced by $\exp$. By \cref{theorem_kovalyov}, $(\mathcal{M}^+, x^y)$ is a model of $\mathsf{IOpen} + \mathsf{T_{x^y}}$. So, we only need to show that, for any odd $n \in \N$, 
    $$(\mathcal M^+, x^y) \vDash \forall x\  \forall y > 0 \ \forall z > 0 \ \Big (\Big(\frac{y}{z}\Big)^x \geq \sum_{k = 0}^n {x \choose k} \big(\frac{y}{z} - 1 \big)^k \Big).$$
    If $x > n$, it is a consequence of \cref{proposition_generalized_Bernoulli}. If $x \in \{0, \dots, n\}$, it is an identity by the Binomial formula.

    Now let $(\mathcal M^+, x^y) \vDash \mathsf{IOpen} + \Txygen$.  By \cref{theorem_kovalyov}, there exists a real closed exponential field $ (\mathcal{R}, \exp)$ such that $\mathcal{M} \subseteq^{\IP}_{x^y} (\mathcal{R}, \exp)$, the function $x^y$ coincides with a power function induced by $\exp$, and 
    $$ (\mathcal{R}, \exp) \vDash \forall x \ \big( \exp(x) \geq 1 + x \big).$$
    We argue that $(\mathcal{R}, \exp) \vDash \Ttwo$. We will use the following notion of a limit: for a function $a: M^+ \to R$ (thought of as a sequence indexed by $M^+$) define
    $$\lim_{m \to \infty} a_m = b\ \ : \iff \ \forall k \in M^{> 0} \ \exists N \in M^+ \ \forall m > N \ \Big(|a_m- b| < \frac{1}{k} \Big)$$
    (here we denoted $a(m)$ by $a_m$ for convenience). We claim that in $(\mathcal R, \exp)$, $\exp(a) = \lim\limits_{m \to \infty} \big(1 + \frac{a}{m} \big)^m$. In order to see this, note that 
    $$(\mathcal R, \exp) \vDash \forall x > - 1 \ \Big(\frac{x}{1 + x} \leq \log(1 + x) \leq x \Big)$$
    (this follows directly from the inequality  $\exp(x) \geq 1 + x $).
    Then, for $a \in R$ and $m \in M^+$, $m > |a|$, the following holds in $(\mathcal R, \exp)$:
    $$\big(1 + \frac{a}{m} \big)^m = \exp\Big(m \log\big(1 + \frac{a}{m}\big)\Big) \geq \exp\big(\frac{a}{1 + \frac{a}{m}} \big)$$
    and 
    $$\big(1 + \frac{a}{m} \big)^m = \exp\Big(m \log\big(1 + \frac{a}{m}\big)\Big) \leq \exp(a).$$
    This implies that $\exp(a) = \lim\limits_{m \to \infty} \big(1 + \frac{a}{m} \big)^m$, since $\lim\limits_{m \to \infty} \frac{a}{1 + \frac{a}{m}}  = a$ and $\exp$ is continuous. 

    Next, let $a = \frac{b}{c} \in R$, where $b \in M$ and $c \in M^{>0}$ (that is, $a$ is an element of the field of fractions of $\mathcal M$), and let $n \in \N$ be odd. Then, in $(\mathcal R, \exp)$ we have
    \begin{align*}
        \exp(a) & = \lim_{m \to \infty} \big(1 + \frac{b}{c m} \big)^m \\
        & \geq \lim_{m \to \infty} \sum_{k = 0}^{n} {m \choose k}\big(\frac{b}{cm}\big)^k &\text{(by }\Txygen) \\
        & = \sum_{k = 0}^{n} \frac{b^k}{c^k k!} = E_n(a).
    \end{align*}
    Since $\mathcal M \subseteq^{IP} \mathcal R$, the ordered field of fractions of $\mathcal M$ is dense in $\mathcal R$ (see \cite[Lemma 7.9]{krapp:2019}). This implies that $\exp(a) \geq E_n(a)$ for any $a \in R$. Hence, $(\mathcal R, \exp) \vDash \Ttwo$.
\end{proof}

\begin{corollary}
    For any odd $n \in \N$, 
    $$\IOpen + \Txygen \vdash \forall t > 0 \ \forall x > n t \  \forall y > 0 \ \forall z > 0 \ \Big (\Big(\frac{y}{z}\Big)^x \geq \left(\sum_{k = 0}^n {x/t \choose k} \big(\frac{y}{z} - 1 \big)^k\right)^t \Big).$$
\end{corollary}

\begin{remark}
    This is a version of the generalized Bernoulli inequality (\cref{def_generalized_bernoulli}) with a ``rational'' $x$. Here the right-hand side is zero whenever the sum is negative. Clearly, by multiplying the both sides of the inequality above on the appropriate powers of $z$, $t$, and $n!$ and case distinction, this formula can be written as a purely $\mathcal L_{\OSR}(x^y)$-sentence. 
\end{remark}

\begin{proof}
    Apply \cref{theorem_x^y_integer_parts_of_RCF+T2} and \cref{proposition_generalized_Bernoulli}.
\end{proof}

\section{Open questions}\label{section_questions}

In this section we discuss the questions that arise from the results established above. 

In \cite{jerabek2024}, E. Jeřábek gave an axiomatization of the theory of the class of \emph{exponential} integer parts, i.e., integer parts whose positive parts are closed under $2^x$, of real closed exponential fields satisfying the growth axiom $\exp(x) > x$ (see \cref{section_introduction}). This theory is not $\Pi_1$-conservative over $\IOpen$, but it is unknown whether it is $\forall$-conservative over $\IOpen$. Motivated by this, we ask similar questions for the theories $\Txy$ and $\Txygen$.
\begin{question}
    Is there a natural axiomatization of the $\mathcal L_{\OSR}$-fragment of each of the theories $\IOpen + \Txy$ and $\IOpen + \Txygen$?  
\end{question}

\begin{question}
    Are the theories $\IOpen + \Txy$ and $\IOpen + \Txygen$ $\forall$-conservative over $\IOpen$?
\end{question}

Next, we are interested in whether \cref{theorem_on_universal_fragment} admits any extensions. Our main question is as follows.

\begin{question}\label[question]{question_universal_fragment_of_R_exp}
    Is $\Ttwo \vdash \Th_\forall (\R_{\exp})$?
\end{question}
In \cite{Dahn1983}, it was shown that the theory $\mathsf{EF} + \forall x \ \big (\exp(x) \geq 1 + x \big)$ does not imply the inequality $\forall x > 0 \ \big (\exp(x) \geq 1 + x +\frac{x^2}{2} \big)$. For an odd $n \in \N$, denote by $\Ttwo^n$ the following finite fragment of $\Ttwo$:
$$\mathsf{EF} + \{\forall x \ \big (\exp(x) \geq E_k(x) \big) \mid k \text{ is odd, }k \leq n\}.$$
It seems that methods of \cite{Dahn1983} can be extended to show that the theory
$\Ttwo^n$ does not imply the inequality $\forall x > 0 \ \big (\exp(x) \geq E_{n + 1}(x) \big)$. If this is the case, it would follow that no finite fragment of $\Ttwo$ imply $\Th_\forall (\R_{\exp})$. 

We also note that \cref{question_universal_fragment_of_R_exp} may require Schanuel's Conjecture. In fact, \cref{lemma_wilkie} uses Schanuel's Conjecture for $n = 1$, which is Lindemann's theorem (if $\alpha$ is a nonzero algebraic number, then $e^\alpha$ is transcendental, see \cite{Baker1975}), but the general case of several variables in \cref{proposition_on_universal_fragment} may require Schanuel's Conjecture for arbitrary $n \in \N$.

Furthermore, our proof of \cref{proposition_generalized_Bernoulli} uses the full theory $\Ttwo$ in order to prove that 
$$\Ttwo \vdash \forall x > - 1\ \forall y > n \ \Big( (1 + x)^y \geq \sum_{k = 0}^n {y \choose k} x^k \Big)$$
for a fixed odd $n \in \N$. However, it would be quite natural if there were an elementary proof of this result, which uses only the inequality $\exp(x) \geq E_n(x)$ directly as in \cite[Lemma 3.10]{kovalyov2026}. This leads to the following question. 
\begin{question}
    Does $$\Ttwo^n \vdash \forall x > - 1\ \forall y > n \ \Big( (1 + x)^y \geq \sum_{k = 0}^n {y \choose k} x^k \Big)$$ hold for any odd $n \in \N$?
\end{question}

Our final question concerns a generalization of Ressayre's result \cite{ressayre:1993}.
\begin{question}
    Does every real closed exponential field with the inequality $\forall x \ \big(\exp(x) \geq 1 + x \big)$ admit an $x^y$-integer part?
\end{question}
Ressayre's result establishes an existence of an exponential integer part, but where closure under the power function $x^y$ is not guaranteed. It seems that this question has not been addressed in the literature. A positive answer to this question would lead to some useful applications of \cref{theorem_x^y_integer_parts_of_RCF+T2} or \cite[Theorem 4.26]{kovalyov2026}. For example, it could be used to show that $\Txygen$ is not finitely axiomatizable over $\IOpen$.

\section*{Funding}
This work was supported by the Russian Science Foundation under grant no.~25-21-00632; see \href{https://rscf.ru/project/25-21-00632/}{https://rscf.ru/project/25-21-00632/}.

\bibliographystyle{unsrt}
\bibliography{references}

\end{document}